\documentclass[11pt,reqno]{amsart}
\usepackage[letterpaper,textwidth=6.32in,textheight=9.04in,centering,headheight=14pt,headsep=18pt]{geometry}
\usepackage[T1]{fontenc}
\usepackage{lmodern,amsmath,amssymb,mathtools,enumitem,microtype,xcolor}
\usepackage[backend=biber,style=alphabetic,sorting=nyt,
            maxalphanames=6,maxbibnames=99,giveninits=true]{biblatex}

\definecolor{links}{RGB}{22,63,105}
\usepackage[colorlinks=true,allcolors=links,bookmarksnumbered=true]{hyperref}
\hypersetup{pdftitle={A Characterization of Constant Nonnegative Sectional Curvature via Quasi-Concavity of First Dirichlet Eigenfunctions},pdfauthor={Yusen Xia}}
\allowdisplaybreaks[2]
\setlist[enumerate]{leftmargin=2.6em,label=\textup{(\roman*)},itemsep=2pt,topsep=4pt}
\usepackage[capitalize]{cleveref}

\newtheorem{theorem}{Theorem}[section]
\newtheorem{lemma}[theorem]{Lemma}
\newtheorem{corollary}[theorem]{Corollary}
\newtheorem{proposition}[theorem]{Proposition}
\theoremstyle{remark}
\newtheorem{remark}[theorem]{Remark}
\numberwithin{equation}{section}
\newcommand{\CP}{\mathbb{CP}}
\newcommand{\R}{\mathbb R}

\newcommand{\Hess}{\nabla^2}
\newcommand{\ip}[2]{\langle #1,#2\rangle}
\newcommand{\dd}{\mathrm{d}}

\DeclareFieldFormat[article,incollection,misc]{title}{#1}
\DeclareFieldFormat[article]{volume}{\mkbibbold{#1}}
\DeclareFieldFormat{eprint:arxiv}{\href{https://arxiv.org/abs/#1}{\mbox{arXiv:#1}}}

\title[Quasi-concavity and Sectional Curvature]{A Characterization of Constant Nonnegative Sectional Curvature via Quasi-Concavity of First Dirichlet Eigenfunctions}
\author{Yusen Xia}
\address{Department of Mathematics, University of California, Santa Barbara, CA 93106, USA}
\email{yusen@ucsb.edu}
\thanks{Y. Xia is partially supported by NSF DMS 2403557.}

\begin{document}
\begin{abstract}
We show that if two planes in $T_pM$ have different sectional
curvatures, then every neighborhood of $p$ contains a smooth
strictly convex domain whose first Dirichlet eigenfunction is
not quasi-concave. As a consequence, on a connected Riemannian
manifold of dimension at least three, quasi-concavity of first
Dirichlet eigenfunctions on all sufficiently small smooth strictly
convex domains characterizes constant nonnegative sectional curvature.
\end{abstract}
\maketitle

\section{Introduction and main results}\label{sec:intro}

Let $\Omega$ be a relatively compact domain with smooth boundary in a Riemannian manifold $(M^m,g)$. Let $u>0$ be a first Dirichlet eigenfunction of $\Omega$, so that
\[
    -\Delta u=\lambda_1 u\quad\text{in }\Omega,\qquad u=0\quad\text{on }\partial\Omega.
\]
The celebrated theorem of Brascamp and Lieb \cite{BL76} asserts that
the first Dirichlet eigenfunction of a bounded convex domain
in Euclidean space is log-concave. The same property holds
on the round sphere \cite{LW87}. One may ask to what extent this
property determines the geometry of the ambient manifold. In fact, one may ask the same question
under the weaker assumption of quasi-concavity, i.e.,
the convexity of all superlevel sets of $u$.
\par In this paper we show that, in dimension at least three,
log-concavity or quasi-concavity on sufficiently small smooth strictly
convex domains characterizes constant nonnegative sectional
curvature.
\begin{theorem}\label{cor:class}
Let $(M^m,g)$ be a connected Riemannian manifold, $m\geq3$. The following are equivalent.
\begin{enumerate}
\item Every point has a neighborhood $U$ such that the first Dirichlet eigenfunction of every smooth strictly convex domain $\Omega\Subset U$ is log-concave.
\item Every point has a neighborhood $U$ such that the first Dirichlet eigenfunction of every smooth strictly convex domain $\Omega\Subset U$ is quasi-concave.
\item $(M,g)$ has constant nonnegative sectional curvature.
\end{enumerate}
\end{theorem}
Therefore, in dimension at least three, the Euclidean and spherical cases are the only possibilities. For surfaces, Khan, Nguyen, Tuerkoen and Wei \cite{KNTW25} constructed sufficiently round ellipsoids in $\R^3$ on which the first Dirichlet eigenfunction is log-concave over convex domains.

\par The main difficulty is to show quasi-concavity forces constant sectional curvature. In fact, we prove the following.
\begin{theorem}\label{thm:local}
Let $(M^m,g)$ be a smooth Riemannian manifold of dimension $m\geq 3$. Assume that at some $p\in M$ there are two tangent planes in $T_pM$ with distinct sectional curvatures.
Then for any neighborhood $U$ of $p$ and any $A>0$, there is a smooth strictly convex domain $\Omega\Subset U$ whose first Dirichlet eigenfunction $u$ satisfies
\begin{equation}\label{eq:failure}
    du_q(V)=0,\qquad \Hess\log u(V,V)>A
\end{equation}
at some regular point $q\in\Omega$ for a unit vector $V\in T_qM$ tangent to the level set. In particular, $u$ is not quasi-concave.
\end{theorem}

The geometric hypothesis of Theorem~\ref{thm:local} is remarkably mild. The hypothesis involves only the curvature tensor at a
single point. In his work on locally symmetric manifolds,
Hsu~\cite{Hsu26failure} constructed counterexamples by collapsing
convex domains onto a domain in a totally geodesic submanifold.
Our construction requires neither local symmetry of the ambient
manifold nor the existence of such a submanifold. Moreover, we
impose no sign condition on the sectional curvature.

Since $\CP^n$ has nonconstant sectional curvature for
$n\geq 2$, \cref{cor:class} immediately implies the following.

\begin{corollary}\label{cor:CP}
For every $n\geq 2$, there are smooth strictly convex
domains in $\CP^n$ whose first Dirichlet eigenfunctions
are not log-concave.
\end{corollary}
This corollary was first proved by Hsu
\cite{Hsu26failure}. Our construction provides an alternative proof.
On the other hand, log-concavity holds under additional
assumptions on the domain. In \cite{Xia26}, we proved
strict log-concavity for smooth $1$-convex domains in
$\CP^2$. Cho \cite{Cho26} obtained quantitative
log-concavity estimates in arbitrary complex dimensions
under a stronger boundary convexity assumption.
Under a symmetry assumption, Hsu \cite{Hsu26} proved
strict log-concavity for $n=2,3,4$.

 \par We now briefly review earlier work on the log-concavity problem.

\subsection{Previous results on the log-concavity problem}\label{sec:history}

The study of convexity properties of first Dirichlet
eigenfunctions dates back to the celebrated work of Brascamp
and Lieb~\cite{BL76}, who proved that the first Dirichlet
eigenfunction of a bounded convex domain in $\mathbb{R}^m$
is log-concave. In particular, all its superlevel sets are
convex. In dimension two, Acker, Payne and Philippin~\cite{APP81}
gave an alternative proof of the convexity of level curves
using the maximum principle and obtained pointwise estimates
for their curvature. Singer, Wong, Yau and Yau~\cite{SWYY85}
subsequently gave a proof of log-concavity by a continuity
argument. A major advance was made by Andrews and
Clutterbuck~\cite{AC11}, who established a sharp modulus of
concavity for the logarithm of the first eigenfunction.

A natural question is whether these convexity properties
extend to Riemannian manifolds. For convex domains on the
round sphere, Lee and Wang~\cite{LW87} proved log-concavity
by adapting the continuity argument of~\cite{SWYY85}.
Stronger quantitative estimates were subsequently obtained
by Dai, He, Seto, Wang, Wei and Zhang (in various subsets)~\cite{SWW19, DaiSetoWei2019, DaiSetoWei2021, HeWeiZhang2020}. Beyond space forms,
Khan, Nguyen, Tuerkoen and Wei~\cite{KNTW25} obtained
quantitative log-concavity estimates on surfaces of positive
curvature under a condition involving the Gaussian curvature
and its derivatives. In particular, their result applies to
all convex domains on sufficiently round ellipsoids in
$\mathbb{R}^3$. This also shows that the dimension assumption
$m\geq 3$ in \cref{cor:class} is essential.

In negative curvature, even quasi-concavity may fail.
Shih~\cite{Shi89} constructed a convex domain in the
hyperbolic plane whose first Dirichlet eigenfunction has
a nonconvex superlevel set. More recently, Bourni,
Clutterbuck, Nguyen, Stancu, Wei and Wheeler~\cite{BCNSWW22}
constructed convex domains in $\mathbb{H}^m$, $m\geq 2$,
where the Hessian of the logarithm of the first eigenfunction has no upper bound. Khan and Nguyen \cite{KN24} extends it to the case whenever the
ambient manifold admits a tangent plane of negative
sectional curvature.

On the other hand, log-concavity can be recovered under
stronger assumptions on the convexity of the boundary.
For horoconvex domains in $\mathbb{H}^m$, Wei and
Xiao~\cite{WX26} obtained a quantitative log-concavity
estimate under a diameter restriction. In the hyperbolic
plane $\mathbb{H}^2$, Dai, Ennis, Nguyen and Wei~\cite{DENW26} removed the
diameter restriction and further showed that every superlevel
set of the first eigenfunction is itself horoconvex.
Very recently, Zhang and Zhou~\cite{ZZ26} extended the strict log-concavity property to horoconvex domains in
all dimensions.

\subsection{Proof strategy and organization of this paper}\label{sec:strategy}
We first explain the main idea
of our construction. Our construction starts with two convex hypersurfaces meeting orthogonally at $p$. The main observation is that the second variation of the angle along a suitable curve in their intersection gives rise to a logarithmic term in the Hessian of $\log u$ which is unbounded from above.


The remainder of the paper is as follows: 
In \S\,\ref{sec:geometry}, we construct two convex
hypersurfaces meeting orthogonally at $p$. Along a
suitable curve in their intersection, the interior angle
has a nondegenerate minimum at $p$, with second derivative
equal to the difference of two sectional curvatures at $p$.

In \S\,\ref{sec:pde}, we show that this variation of the
angle gives rise to a logarithmic term in the asymptotic
expansion of the second tangential derivative of the
first Dirichlet eigenfunction near the edge (see \cref{prop:expansion}).

In \S\,\ref{sec:finish}, we prove the main theorems in this paper. We first prove \cref{thm:local} by combining the asymptotic expansion near the edge with
a smooth strictly convex approximation of the domain.
We finally deduce \cref{cor:class}.
\section{Two convex hypersurfaces meeting at a right angle}\label{sec:geometry}

Let $p\in M$ as in \cref{thm:local}. Without loss of generality, we may assume the two planes with distinct sectional curvatures in $T_pM$ share a common unit vector $X$. Denote by $R_X$ the Jacobi operator $R_XY=R(Y,X)X$
on $X^\perp$. Since $K(X,Y)=\ip{R_XY}{Y}$ for any
unit vector $Y\perp X$, $R_X$ has at least two distinct
eigenvalues $k_1>k_2$. Let $Y,Z$ be corresponding
orthonormal eigenvectors. Taking
\[
    N_1=\frac{Y+Z}{\sqrt{2}},\qquad
    N_2=\frac{Y-Z}{\sqrt{2}},
\]
we have
\begin{equation}\label{eq:c}
    c:=\ip{R_XN_1}{N_2}=\frac{k_1-k_2}{2}>0.
\end{equation}

\par We shall construct local
coordinates $(y_1,y_2,z)\in\R^2\times\R^{m-2}$ in which the two hypersurfaces with normal vector $N_i$ are
given by $y_i=0, i=1,2$. The coordinates $z$ parametrize their
intersection, and we choose $t=z_1$ so that $\partial_t|_p=X$. We shall see that the second
derivative of the interior angle in the $X$-direction
is precisely $2c$.

Choose an orthonormal basis $E_1=X,E_2,\ldots,E_{m-2}$ of
$\operatorname{span}\{N_1,N_2\}^\perp$. Let $z_1,\ldots,z_{m-2}$ be the geodesic normal coordinate
functions at $p$ corresponding to $E_1,\ldots,E_{m-2}$,
respectively. In particular, $t=z_1$ is the normal coordinate
in the $X$-direction. Let $d:= d(p,\cdot)$ be the distance function to $p.$ We construct $y_1,y_2$
as concave defining functions for the two hypersurfaces.

\begin{lemma}\label{lem:jet}
There are smooth functions $y_1,y_2$ near $p$ such that, for
$i=1,2$ and $H_i=\Hess y_i$,
\begin{align}
    y_i(p)&=0,\qquad \nabla y_i(p)=N_i,\qquad
    H_i(p)=-g_p+X^\flat\otimes X^\flat,\label{eq:jet1}\\
    (\nabla_W H_i)_p(X,X)&=0\qquad\text{for every }W\in T_pM.\label{eq:jet2}
\end{align}
Moreover, $H_i$ is negative definite away from $p$ in this neighborhood.
\end{lemma}

\begin{proof} 
For $q$ near $p$, put
\[
    G_i(q)=\ip{\exp_p^{-1}(q)}{N_i}
    -\tfrac12\bigl(d(q)^2-t(q)^2\bigr).
\]
Since $\Hess(d^2)_p=2g_p$, the function $G_i$ satisfies
\eqref{eq:jet1}. To obtain \eqref{eq:jet2}, consider the
linear functional $\ell_i$ on $T_pM$ given by
\[
    \ell_i(W)=(\nabla_W\Hess G_i)_p(X,X).
\]
Since $G_i$ vanishes along the geodesic
$\tau\mapsto\exp_p(\tau X)$, we have $\ell_i(X)=0$.
Set
\[
    \widetilde G_i(q)=G_i(q)
    -\tfrac12 t(q)^2\ell_i(\exp_p^{-1}(q)).
\]
The cubic correction leaves \eqref{eq:jet1} unchanged.
Moreover, by the product rule,
\[
    (\nabla_W\Hess\widetilde G_i)_p(X,X)
    =\ell_i(W)-\ell_i(W)-2\ip{W}{X}\ell_i(X)=0.
\]
Thus $\widetilde G_i$ satisfies both \eqref{eq:jet1}
and \eqref{eq:jet2}.

In a smooth orthonormal frame whose first vector equals $X$ at $p$,
\[
    \Hess\widetilde G_i=
    \begin{pmatrix}
        O(d^2)&O(d)\\
        O(d)&-I+O(d)
    \end{pmatrix}.
\]
Indeed, the first entry vanishes to second order by \eqref{eq:jet2},
as the terms from differentiating the frame vanish at $p$ by
\eqref{eq:jet1}.
Completing the square gives $\Hess\widetilde G_i\leq Cd^2g$ near $p$.
Shrinking the neighborhood so that $\Hess(d^2)\geq g$, we have
\[
    \Hess(d^4)=2d^2\Hess(d^2)+2\,\dd(d^2)\otimes\dd(d^2)
    \geq 2d^2g.
\]
Thus $y_i:=\widetilde G_i-Kd^4$ has the desired properties for $K$
sufficiently large, since $d^4$ vanishes to fourth order at $p$.
\end{proof}

\begin{remark}
    The purpose of imposing \eqref{eq:jet2} is to ensure that
the second variation of the angle between the two
hypersurfaces along the edge is determined solely by the curvature tensor
at $p$, as we shall see below.
\end{remark}

Choose a sufficiently small strongly convex normal ball $B_b(p)$
on which Lemma~\ref{lem:jet} holds and $\Hess(d^2)\geq g$. Let
\begin{equation}\label{eq:domain}
    D=\{q\in B_b(p):y_1(q)>0,\ y_2(q)>0\}.
\end{equation}
By \eqref{eq:jet1}, the gradients of $y_i$ and $z_\mu$ form an
orthonormal basis at $p$. Thus, after decreasing $b$ if necessary,
\begin{equation}\label{eq:coords}
    (y,z)=(y_1,y_2,z_1,\ldots,z_{m-2}),\qquad t=z_1,
\end{equation}
are coordinates on $B_b(p)$ centered at $p$, with
$\partial_{y_i}|_p=N_i$ and $\partial_{z_\mu}|_p=E_\mu$.
In particular, $D$ is nonempty. It is geodesically convex by
concavity of $y_1,y_2$.
Its two faces meet along the edge $E=\{y_1=y_2=0\}$ in $B_b(p)$.
The restriction of $d^2$ to either hypersurface $y_i=0$ or to $E$
has a nondegenerate minimum at $p$. Thus, for small $b$, the sphere
$\partial B_b(p)$ meets all three transversally, and $D$ is Lipschitz.

The curve $\gamma(t)$ given by
\[
    y=0,\qquad z=(t,0,\ldots,0)
\]
lies in the edge $E$ and satisfies $\dot\gamma(0)= \partial_t|_{t=0}=X$. Let
\[
    a^{ij}(y,z)=\ip{\nabla y_i}{\nabla y_j},\qquad 1\leq i,j\leq2.
\]
The matrix $(a^{ij})$ is the $y$-block of the inverse metric.
On $E$ it also determines the angle between the two faces.

\begin{lemma}\label{lem:angle}
At $(y,z)=(0,0)$, we have
\begin{align}
    \nabla_{\partial_t}\partial_t&=0,\qquad
    a^{ij}=\delta_{ij},\qquad \partial_t a^{ij}=0,\label{eq:zero}\\
    \partial_{tt}a^{ij}&=2\ip{R_XN_i}{N_j}.\label{eq:second}
\end{align}
In particular, $\partial_{tt}a^{12}=2c$.
\end{lemma}

\begin{proof}
For each coordinate function $f=y_i$ or $z_\mu$, we have
$\partial_{tt}f=0$ and $\Hess f(p)(X,X)=0$. Hence
\[
    \dd f_p\bigl(\nabla_{\partial_t}\partial_t|_p\bigr)
    =\partial_{tt}f(p)-\Hess f(p)(X,X)=0.
\]
This proves the first identity in \eqref{eq:zero}. The remaining
two follow from \eqref{eq:jet1} and $H_i(p)(X,\cdot)=0$.

Differentiating $\ip{\nabla y_i}{\nabla y_j}$ twice along $\gamma$
at $t=0$ and using $\nabla_{\partial_t}\partial_t|_p=0$ and
$\nabla_X\nabla y_i=0$ at $p$, we obtain
\[
    \partial_{tt}a^{ij}(0,0)
    =(\nabla_XH_i)_p(X,N_j)+(\nabla_XH_j)_p(X,N_i).
\]
By symmetry of $H_i$, commutation of covariant derivatives and
\eqref{eq:jet2},
\begin{align*}
    (\nabla_XH_i)_p(X,N_j)
    &=(\nabla_{N_j}H_i)_p(X,X)+\ip{R(X,N_j)N_i}{X}\\
    &=\ip{R_XN_j}{N_i}.
\end{align*}
Equation \eqref{eq:second} follows from the symmetry of $R_X$.
\end{proof}

The angle between the inward normals is supplementary to the interior
angle $\alpha$ of $D$. Along $\gamma$,
\[
    \cos\alpha(t)=-\frac{a^{12}}{\sqrt{a^{11}a^{22}}}\bigg|_{\gamma(t)}.
\]
Therefore Lemma~\ref{lem:angle} gives 
\[\alpha(0)=\frac{\pi}{2}, \quad \alpha'(0)=0, \quad \alpha''(0)=2c.\]
The diagonal entries
in \eqref{eq:second} need not vanish. We shall see that their
contributions to the equation for $u_{tt}$ are of lower order.

\section{The first eigenfunction near the edge}\label{sec:pde}

In this section we study the asymptotic behavior of the eigenfunction near the edge. Let $u>0$ be the $L^2$-normalized first Dirichlet eigenfunction of $D$
and let $\lambda=\lambda_1(D)$. We write $(y,z)$ in \eqref{eq:coords}
as $(r,\theta,z)$ using polar coordinates in the $y$-plane,
\[
    y=(r\cos\theta,r\sin\theta),\qquad r=|y|,\quad 0<\theta<\pi/2.
\]
This section is devoted to prove the following proposition which identifies the
logarithmic term in $u_{tt}$ on the slice $\{z=0\}$.

\begin{proposition}\label{prop:expansion}
There are constants $a>0$ and $a_1\in\R$ such that, as $r\downarrow0$,
\begin{align}
 u(r,\theta,0)&=\tfrac a2 r^2\sin(2\theta)+O(r^{5/2}),\label{eq:uexp}\\
 u_t(r,\theta,0)&=\tfrac{a_1}2 r^2\sin(2\theta)+O(r^{5/2}),\label{eq:utexp}\\
 u_{tt}(r,\theta,0)&=-\frac{4ca}{\pi}r^2\log r\sin(2\theta)+O(r^2).\label{eq:uttexp}
\end{align}
Here in the last line $c>0$ is defined by \eqref{eq:c}. The $j$-th derivatives in $y$ of the remainders in \eqref{eq:uexp} and
\eqref{eq:utexp} are $O(r^{5/2-j})$ for $j=1,2$.
\end{proposition}
The logarithmic term in \eqref{eq:uttexp} will play a crucial role in \S~\ref{sec:finish},
where we show that the Hessian of $\log u$ tends to $+\infty$
in a suitable unit direction tangent to the level sets of $u$
as $r\downarrow 0$ (see \eqref{eq:mainlimit}).

We use $D_y$ and $\Delta_y$ for the Euclidean gradient and Laplacian
in $y$. In particular,
\[
    \Delta_y=\partial_{rr}+\frac1r\partial_r
              +\frac1{r^2}\partial_{\theta\theta},\qquad
    y_1y_2=\tfrac12 r^2\sin(2\theta).
\]

\subsection{Tangential derivatives of $u$}

\begin{lemma}\label{lem:tangential}
Near $p$, for $r>0$ and up to either open face, we have
\begin{equation}\label{eq:tangential}
    |D^j\partial_z^\beta u|\leq C r^{3/2-j},
    \qquad |\beta|\leq4,\quad 0\leq j\leq3,
\end{equation}
where $D^j$ denotes ordinary derivatives of order $j$ in $(y,z)$.
\end{lemma}

\begin{proof}
Choose $R,b_0>0$ so small that the cylinder $r<R$, $|z|<b_0$
lies in $B_b(p)$. We work in the part of this cylinder where $y_1,y_2>0$.
For $|z_0|\leq b_0/2$, set
\[
    W=r^{3/2}\psi(\theta)+|z-z_0|^2,\qquad
    \psi(\theta)=\cos\bigl(\tfrac74(\theta-\tfrac\pi4)\bigr).
\]
Since $\Delta_y W=-\tfrac{13}{16}r^{-1/2}\psi$ and
$a^{ij}(0,0)=\delta_{ij}$, we have
\[
    \Delta_g W=-\tfrac{13}{16}r^{-1/2}\psi
          +O\bigl((r+|z|)r^{-1/2}\bigr)+O(1).
\]
Thus $\min_{[0,\pi/2]}\psi>0$ gives, on a sufficiently small cylinder
and uniformly in $z_0$,
\begin{equation}\label{eq:upperbarrier}
    \Delta_g W\leq -c_0r^{-1/2},\qquad c_0>0.
\end{equation}

We argue by induction on $|\beta|$, shrinking the cylinder at each step.
For $v=\partial_z^\beta u$ we have
\[
    (\Delta_g+\lambda)v=[\Delta_g,\partial_z^\beta]u=:f.
\]
If $\beta=0$, then $f=0$ and $v=u$ is bounded. Otherwise \eqref{eq:tangential} at the preceding
order gives $v=O(r^{1/2})$ and $Dv=O(r^{-1/2})$. In particular,
$v\in H^1$ since the area element in the $y$-plane is
$r\,\dd r\,\dd\theta$. Each term of $f$ involves at most two ordinary derivatives
of a lower order tangential derivative of $u$, so $f=O(r^{-1/2})$.

In either case $\Delta_g v=O(r^{-1/2})$ and $v$ has zero trace on both
faces since the $z$-directions are tangential. On $r=R$ or $|z|=b_0$,
$W$ has a uniform positive lower bound. By \eqref{eq:upperbarrier}
and weak comparison, $|v|\leq CW$ with $C$ independent of $z_0$.
Taking $z_0=z$ yields $v=O(r^{3/2})$
for $|z|\leq b_0/2$.

At each step we also estimate $v$ in the rescaled $C^{3,1/2}$ norm.
Fix a point $(y_0,z_0)$ and put $r_0=|y_0|$. If both components
of $y_0$ are greater than $r_0/8$, we take a ball of radius $r_0/8$
centered at $(y_0,z_0)$. Otherwise, we take a half ball of radius
$r_0/2$ centered at the projection of $(y_0,z_0)$ onto the nearest
face. In either case $r$ is comparable to $r_0$ throughout the ball.

After dilation by $1/r_0$, denote by $\widetilde v,\widetilde f$
the rescaled functions. The coefficients of the rescaled equation
are uniformly smooth and uniformly elliptic, and its right hand
side is $r_0^2\widetilde f$. By the above barrier argument,
\[
    \|\widetilde v\|_{C^0}\leq Cr_0^{3/2}.
\]
We claim that
\[
    \|r_0^2\widetilde f\|_{C^{1,1/2}}\leq Cr_0^{3/2}.
\]
Indeed, when $\beta=0$, we have $f=0$. Otherwise, each term
of $f$ is a smooth coefficient times at most two ordinary
derivatives of $\partial_z^\gamma u$ with $|\gamma|<|\beta|$.
Since each ordinary derivative introduces a factor $r_0^{-1}$
under rescaling, we have
\[
    \|r_0^2\widetilde f\|_{C^{1,1/2}}
    \leq C\sum_{|\gamma|<|\beta|}
    \|\widetilde{\partial_z^\gamma u}\|_{C^{3,1/2}}
    \leq Cr_0^{3/2}
\]
by induction.

Using successively smaller concentric balls at each step,
interior and flat boundary Schauder estimates~\cite[Ch.~6]{GT01}
give
\[
    \|\widetilde v\|_{C^{3,1/2}}
    \leq C\left(\|\widetilde v\|_{C^0}
    +\|r_0^2\widetilde f\|_{C^{1,1/2}}\right)
    \leq Cr_0^{3/2}.
\]
Here the norm on the left hand side is taken on a smaller ball
or half ball. Scaling back, we get
\[
    |D^j v(y_0,z_0)|\leq Cr_0^{3/2-j},
    \qquad 0\leq j\leq 3.
\]
This completes the induction and proves \eqref{eq:tangential}.
\end{proof}

\subsection{A Poisson equation in the quadrant}

\begin{lemma}\label{lem:quadrant}
Let $v$ be continuous on the closed quarter disk
$0\leq r\leq R$, $0\leq\theta\leq\pi/2$, smooth away from the
vertex and zero on both straight sides. Suppose
\begin{equation}\label{eq:poisson}
    \Delta_y v=C_*+h,\qquad h=O(r^{1/2}).
\end{equation}
Then
\begin{equation}\label{eq:logterm}
    v=\frac{C_*}{\pi}r^2\log r\sin(2\theta)+O(r^2).
\end{equation}
If $C_*=0$ and $r|D_y h|=O(r^{1/2})$, there is a constant $a_v$ such that
\begin{equation}\label{eq:quadexp}
    D_y^j(v-a_v y_1y_2)=O(r^{5/2-j}),\qquad 0\leq j\leq2.
\end{equation}
\end{lemma}

\begin{proof}
For each fixed $r>0$, we expand $v$ and $f=\Delta_y v$ in
Fourier sine series on $[0,\pi/2]$. Denote by
\[
    v_n(r)=\frac{4}{\pi}\int_0^{\pi/2}
    v(r,\theta)\sin(2n\theta)\,d\theta
\]
the $n$-th Fourier coefficient of $v$, and define $f_n(r)$
similarly. Since $v$ vanishes on both straight sides,
integrating by parts twice in $\theta$ gives
\[
    \int_0^{\pi/2}v_{\theta\theta}\sin(2n\theta)\,d\theta
    =-4n^2\int_0^{\pi/2}v\sin(2n\theta)\,d\theta.
\]
It follows from the expression of $\Delta_y$ in polar
coordinates that
\[
    L_nv_n=f_n,\qquad
    L_n=\frac{d^2}{dr^2}+\frac1r\frac{d}{dr}
    -\frac{4n^2}{r^2}.
\]
For the first mode,
\[
   \bigl(r^5(v_1/r^2)'\bigr)'=r^3f_1,\qquad
   f_1=\frac4\pi\int_0^{\pi/2}f\sin(2\theta)\,\dd\theta
       =\frac{4C_*}{\pi}+O(r^{1/2}).
\]
Integrating twice and using boundedness at the vertex gives
\[
    v_1=r^2\left(b+\frac{C_*}{\pi}\log r\right)+O(r^{5/2})
\]
for some $b\in\R$.

Set $q=5/2$ if $C_*=0$ and $q=2$ otherwise. For $n\geq2$,
$|f_n|\leq Cr^{q-2}$ uniformly in $n$. Since $v_n(0)=0$ and
$L_n r^q=-(4n^2-q^2)r^{q-2}$, comparison on $(0,R)$ gives
\[
    |v_n(r)|\leq |v_n(R)|(r/R)^{2n}+\frac{Cr^q}{4n^2-q^2}.
\]
The coefficients $v_n(R)$ are uniformly bounded, so the sum over
$n\geq2$ is $O(r^4)+O(r^q)$ as $r\downarrow0$. This proves
\eqref{eq:logterm} and, when $C_*=0$, \eqref{eq:quadexp} for $j=0$
with $a_v=2b$. Applying rescaled Schauder estimates to $v-a_v y_1y_2$
and using the bound on $r|D_y h|$ gives the result for $j=1,2$.
\end{proof}

\subsection{Proof of Proposition~\ref{prop:expansion}}

Write the eigenfunction equation as
\begin{equation}\label{eq:split}
    \sum_{i,j=1}^2 a^{ij}u_{y_i y_j}+Pu=0,
\end{equation}
where $P$ includes $\lambda$ and all terms with at most one
$y$-derivative. In what follows we evaluate the differentiated
equations at $z=0$ and write $h=O_1(r^\sigma)$ if
$|h|+r|D_yh|\leq Cr^\sigma$.
By Lemma~\ref{lem:tangential}, for $\ell=0,1,2$,
\begin{equation}\label{eq:lower}
    \partial_t^\ell(Pu)=O_1(r^{1/2}),\qquad
    D_y^2\partial_t^\ell u=O_1(r^{-1/2}).
\end{equation}
Since $a^{ij}-\delta_{ij}$ and $\partial_t a^{ij}$ are both
$O_1(r)$ by \eqref{eq:zero}, \eqref{eq:split} and its first
$t$-derivative give
\[
    \Delta_y u=O_1(r^{1/2}),\qquad
    \Delta_y u_t=O_1(r^{1/2}).
\]
Applying \eqref{eq:quadexp} to $u$ and $u_t$ proves \eqref{eq:uexp}
and \eqref{eq:utexp} with the stated derivative bounds. Since the
leading term in \eqref{eq:uexp} is $a y_1y_2$, we have
\begin{equation}\label{eq:secondnormal}
    u_{y_1y_2}=a+O(r^{1/2}),\qquad
    u_{y_1y_1},\,u_{y_2y_2}=O(r^{1/2}).
\end{equation}
Thus only the mixed $y$-derivatives contribute to the constant
term when we differentiate \eqref{eq:split} twice in $t$. Indeed,
by \eqref{eq:lower}, \eqref{eq:secondnormal} and \eqref{eq:second},
\begin{align*}
    \Delta_y u_{tt}
    &=-\sum_{i,j=1}^2(\partial_{tt}a^{ij})u_{y_i y_j}+O(r^{1/2})\\
    &=-2a\,\partial_{tt}a^{12}(0,0)+O(r^{1/2})
     =-4ca+O(r^{1/2}).
\end{align*}
Applying \eqref{eq:logterm} with $C_*=-4ca$ proves \eqref{eq:uttexp}.

It remains to show that $a>0$. Let $\rho=(r^2+|z|^2)^{1/2}$ be
the Euclidean norm of $(y,z)$ and set
\[
    Q=y_1y_2-\delta\rho^2=\tfrac12r^2\sin(2\theta)-\delta\rho^2.
\]
Since the metric is Euclidean at $p$,
\[
    \Delta_g Q=-2m\delta+O(\rho),\qquad
    |\nabla Q|_g^2\geq (1-C\rho)(2-8\delta)Q
    \quad\text{where }Q>0.
\]
Choosing $\delta>0$ small and then $\rho_0>0$ sufficiently small gives
\[
    Q\Delta_g Q+\tfrac18|\nabla Q|_g^2>0
    \quad\text{in }\mathcal C=\{y_1,y_2>0,\ Q>0,\ \rho<\rho_0\}.
\]
Hence $Q^{9/8}$ is subharmonic in $\mathcal C$. We now compare $Q^{9/8}$ with $u$ on $\partial\mathcal C$.
On the lateral boundary $\{Q=0\}$ of $\mathcal C$, we have $Q=0$.
On the other hand, on the closed cap where $\rho=\rho_0$
and $Q\geq 0$, we have
\[
    y_1y_2\geq\delta\rho_0^2>0.
\]
Thus the closed cap is compactly contained in $D$.
Since $u$ is positive in $D$, it attains a positive minimum
on the cap. Hence we may choose $c_1>0$ sufficiently small
so that
\[
    u\geq c_1Q^{9/8}\qquad\text{on }\partial\mathcal C.
\]
Moreover, by the subharmonicity of $Q^{9/8}$,
\[
    \Delta_g(u-c_1Q^{9/8})
    =-\lambda u-c_1\Delta_g Q^{9/8}<0
    \qquad\text{in }\mathcal C.
\]
It follows from the minimum principle that
$u\geq c_1Q^{9/8}$ throughout $\mathcal C$.
On the bisector $\theta=\pi/4$ of the slice $z=0$, we have
$Q=(1/2-\delta)r^2$. Hence $u\geq c_2r^{9/4}$ there for some
$c_2>0$.

Assume for contradiction that $a=0.$ Then by \eqref{eq:uexp}, we have $u\leq Cr^{5/2}.$ Together with $u\geq c_2r^{9/4}$ it implies $0<c_2 \leq C r^{1 / 4} \longrightarrow 0,$ a contradiction. Hence $a>0$ as we desired.
\qed

\section{Proof of main theorems}\label{sec:finish}

With the above preparations, we are ready to prove \cref{thm:local}.
\begin{proof}[Proof of \cref{thm:local}]

Choose $b$ in \eqref{eq:domain} so that $\overline{B_b(p)}\subset U$.
At the point $q_r=(r,\pi/4,0)$ on the bisector,
Proposition~\ref{prop:expansion} gives
\begin{equation}\label{eq:bisector}
    u=\tfrac a2r^2+O(r^{5/2}),\qquad
    u_r=ar+O(r^{3/2}),\qquad u_t=O(r^2).
\end{equation} 
To obtain
a vector tangent to the level set of $u$ at $q_r$, set
\[
    T_r=\partial_t-\frac{u_t}{u_r}\partial_r,\qquad
    V_r=\frac{T_r}{|T_r|_g}.
\]
Then $\dd u(T_r)=0$. Since $u_t/u_r=O(r)$ and the metric at $p$ is
Euclidean in $(y,z)$, we have $T=\partial_t-O(r)\partial_r$ and $|T_r|_g^2=1+O(r)$.

We claim that $\Hess u(T_r,T_r)=u_{tt}+O(r^2)$. Indeed,
$|\nabla u|_g=O(r)$ by \eqref{eq:tangential} and \eqref{eq:uexp},
while $u_{tr}=O(r)$ and $u_{rr}=O(1)$ by
Proposition~\ref{prop:expansion}. The coefficients of
$\partial_r=\cos\theta\,\partial_{y_1}+\sin\theta\,\partial_{y_2}$
are constant in $r$ and $t$. Thus $\nabla_{\partial_t}\partial_r$
and $\nabla_{\partial_r}\partial_r$ are bounded in the smooth chart
$(y,z)$, while $\nabla_{\partial_t}\partial_t=O(r)$ by \eqref{eq:zero}.
It follows that
\[
    \Hess u(\partial_t,\partial_t)=u_{tt}+O(r^2),\qquad
    \Hess u(\partial_t,\partial_r)=O(r),\qquad
    \Hess u(\partial_r,\partial_r)=O(1).
\]
The claim follows since $u_t/u_r=O(r)$. By \eqref{eq:uttexp}
and \eqref{eq:bisector},
\begin{equation}\label{eq:mainlimit}
    \Hess\log u(V_r,V_r)
    =\frac{\Hess u(T_r,T_r)}{u|T_r|_g^2}
    =\frac{u_{tt}+O(r^2)}{u(1+O(r))}
    =-\frac{8c}{\pi}\log r+O(1)\longrightarrow+\infty
\end{equation}
as $r\downarrow 0.$ 

We now approximate the Lipschitz domain $D$ by smooth strictly convex domains. Fix $r>0$ so small that the left hand side of \eqref{eq:mainlimit}
exceeds $A$. Set
\[
    \Phi=-\log\bigl((b^2-d^2)y_1y_2\bigr),\qquad
    D_j=\{q\in D:\Phi(q)<j\}.
\]
Since $y_1,y_2$ are concave and $\Hess(d^2)\geq g$, we have
$\Hess\Phi\geq g/(b^2-d^2)$. Moreover, $\Phi$ tends to $+\infty$
at $\partial D$. Hence $D_j\Subset D$ is smooth and strictly convex
for all sufficiently large $j$, and $D_j\uparrow D$.
For the positive $L^2$-normalized first eigenfunctions $u_j$ of $D_j$,
\begin{equation}\label{eq:conv}
    \lambda_1(D_j)\downarrow\lambda_1(D),\qquad
    u_j\longrightarrow u\quad\text{in } C^2_{\mathrm{loc}}(D).
\end{equation}
Indeed, testing the Rayleigh quotient on $C_c^\infty(D)$ gives the
first assertion. The second follows by Rellich compactness of the zero
extensions, simplicity of $\lambda_1(D)$ and interior elliptic estimates.

At the fixed point $q_r$, \eqref{eq:conv} gives
$(u_j)_r\to u_r>0$. For large $j$ we may therefore set
\[
    T_{r,j}=\partial_t-\frac{(u_j)_t}{(u_j)_r}\partial_r,\qquad
    V_{r,j}=\frac{T_{r,j}}{|T_{r,j}|_g}.
\]
Then $\dd u_j(V_{r,j})=0$ and $V_{r,j}\to V_r$. By \eqref{eq:conv},
$\Hess\log u_j(V_{r,j},V_{r,j})>A$ for all sufficiently large $j$.
This proves \eqref{eq:failure} with $\Omega=D_j$ and $q=q_r$.

Along the geodesic through $q_r$ with initial velocity $V_{r,j}$,
$u_j$ has a strict local minimum at $q_r$. Thus the superlevel set
$\{u_j>u_j(q_r)\}$ contains two nearby points on this geodesic but
omits their midpoint $q_r$. This proves Theorem~\ref{thm:local}. 
\end{proof}


Finally, we prove \cref{cor:class}.

\begin{proof}[Proof of Theorem~\ref{cor:class}]
Clearly (i) $\Rightarrow$ (ii). If (ii) holds, then \cref{thm:local} forces sectional curvature at each $p\in M$ to be independent of the two-plane in $T_pM$. Since $m\ge 3$, Schur's lemma implies that $M$ has constant sectional curvature. 
\par It remains to rule out the case of negative curvature. By \cite{BCNSWW22}, there are convex domains in $\mathbb H^n$ of arbitrarily diameter whose first Dirichlet eigenfunction is not quasi-concave. Hence (ii) $\Rightarrow$ (iii).
\par (iii) $\Rightarrow$ (i) follows from the results of Brascamp-Lieb and Lee-Wang \cite{BL76, LW87}.
\end{proof}

\subsection*{AI disclosure statement}
OpenAI's ChatGPT and Codex were used in developing the construction, deriving the estimates near the edge, checking the calculations and revising this draft.

\subsection*{Acknowledgment}
The author would like to express his sincere gratitude to his doctoral advisor, Professor Guofang Wei, for suggesting the problem of log-concavity on $\CP^n$, for many insightful discussions,
and for her generous guidance, encouragement, and support throughout the
development of this work.

\printbibliography[title={References}]
\end{document}